\documentclass[12pt,leqno]{amsart}
\usepackage[a4paper,margin=28mm]{geometry}
\usepackage[T1]{fontenc}
\usepackage{lmodern}
\usepackage{amsmath,amssymb,amsthm}
\PassOptionsToPackage{expansion=false}{microtype}
\usepackage{booktabs,array,enumitem,microtype}
\usepackage{tikz}
\usepackage[hidelinks]{hyperref}

\hypersetup{
  pdftitle={A disconnected flip graph for 31 points in \unichar{8477}\unichar{8308} via toric fivefolds},
  pdfauthor={Osamu Fujino and Hiroshi Sato}
}

\newtheorem{theorem}{Theorem}[section]
\newtheorem{proposition}[theorem]{Proposition}
\newtheorem{lemma}[theorem]{Lemma}
\newtheorem{corollary}[theorem]{Corollary}
\theoremstyle{definition}

\newtheorem{remark}[theorem]{Remark}
\numberwithin{equation}{section}
\newcommand{\Q}{\mathbb Q}
\newcommand{\R}{\mathbb R}
\newcommand{\Z}{\mathbb Z}
\newcommand{\OO}{\mathcal O}
\newcommand{\conv}{\operatorname{conv}}
\setlist[enumerate]{label=\textup{(\roman*)},leftmargin=*}
\title[Flip graphs and toric fivefolds]{A disconnected flip graph
for $31$ points in {$\mathbb R^4$} \mbox{via toric fivefolds}}
\author[Osamu Fujino]{Osamu Fujino}
\author[Hiroshi Sato]{Hiroshi Sato}
\address{Department of
Mathematics, Graduate School of Science,
Kyoto University,\newline Kyoto 606-8502, Japan}
\email{fujino@math.kyoto-u.ac.jp}
\address{Department of Applied Mathematics,
Faculty of Science, Fukuoka University,\newline
8-19-1, Nanakuma, Jonan-ku, Fukuoka 814-0180, Japan}
\email{hirosato@fukuoka-u.ac.jp}


\date{2026/12/21, version 0.21}

\begin{document}

\begin{abstract}
We construct a set of $31$ lattice points in $\mathbb R^4$
with a disconnected flip graph, answering the four-dimensional
part of a question of Santos. Both the flip graph and its
induced subgraph on triangulations using all $31$ points have
at least five connected components, including four
$18$-dimensional cubes.

Starting from Santos's rigidly oriented triangulation of the
$3$-sphere, we construct a smooth complete toric fivefold that
cannot be made projective by toric flips, flops, and anti-flips.
This disproves the Fujino--Sato conjecture in dimension five.
Our fivefold shares its $32$ rays and its anticanonical model
with a smooth projective toric fivefold.

Eighteen independent flops give $2^{18}$ fans, from which
we construct triangulations of the $31$ points.
We show that every geometric flip from any of these triangulations
induces an elementary contraction of the corresponding fivefold.
By classifying all such contractions, we prove that these
triangulations form an entire connected component of the flip graph.
\end{abstract}

\maketitle

\section{Introduction}

Santos asked whether a finite point configuration of dimension
three or four can have a disconnected flip graph
\cite[Introduction]{Santos05}. We answer this question in
dimension four with a set of $31$ lattice points.

A triangulation of a finite point set $\mathcal A$ is a geometric
triangulation of its convex hull with vertices in $\mathcal A$.
The \emph{flip graph} has all these triangulations as vertices
and geometric bistellar flips as edges (see Section~\ref{sec:section}).
A triangulation may omit points of $\mathcal A$. We call it \emph{full}
if it uses every point. We keep the points fixed and do not identify
triangulations under symmetries.

\begin{theorem}\label{thm:disconnected}
Let $E=\{(0,0),(1,0),(0,1),(-1,-1)\}$. The flip graph of
\[
  \mathcal A=(E\times E)\cup 2(E\times E)\subset\mathbb Z^4
\]
and its induced subgraph on full triangulations each have
at least five connected components. At least four connected
components are common to both graphs, each isomorphic to the
graph of the $18$-dimensional cube.
\end{theorem}

The convex hull of $\mathcal A$ is a product of two triangles
and has nine parallelogram faces.
In each of these four components, one can independently exchange
the diagonals of these nine faces and of their nine half-sized
copies obtained by scaling about the origin.
No matter how many exchanges one makes, no other flip becomes
possible.
In particular, no flip from any of these triangulations can
delete a point.

Only nine of the $31$ points are vertices of the convex hull.
Moreover, $0,u,2u$ are collinear for every nonzero $u\in E\times E$.
Thus $\mathcal A$ is neither in convex position nor in general
position.
Santos asked about general position separately
\cite[Introduction]{Santos05}.

Santos constructed a configuration of $324$ points in dimension
six with an isolated triangulation \cite[Theorem~1]{Santos2000},
and later a configuration of $50$ points in dimension five with
a disconnected flip graph \cite{Santos05}.\footnote{For the $26$-point configuration
also considered in \cite{Santos05}, Rambau \cite{Rambau26} found
a sequence of flips from the proposed triangulation to a regular
one. This alone does not determine whether the flip graph of
that configuration is connected.}
For the $50$-point configuration, Santos also described an induced
subgraph isomorphic to the graph of a product of $48$ triangles
(see the discussion after \cite[Corollary~2.4]{Santos05}).
In our four-dimensional example, each of the four cubes forms
an entire connected component.

We start from a rigidly oriented triangulation of the
$3$-sphere due to Santos \cite[Theorem~10]{SantosFew}.
In his layered construction, Santos had already considered
removing the star of the negative pole
\cite[Remark~13]{SantosFew}. His upper bound of $21$ flips
concerns a single triangulation. We need to control
all flips at every triangulation reachable from our initial one.

Why pass to dimension five?
We realize a two-layer variant of Santos's construction
as a smooth complete five-dimensional fan.
This allows us to study geometric flips in dimension four
via elementary contractions of toric fivefolds.

Why use two layers?
In our four-dimensional base fan, nine diagonal exchanges
are independent.
Yet a single exchange can make an additional flop possible
(Remark~\ref{rem:base-flops}).
In the two-layer fan, certain cones meeting both layers
rule out the analogous flop in either layer.
These cones survive all eighteen independent exchanges,
nine in each layer.

The edges between the layers likewise remain unchanged
and record Santos's rigid orientation.
We use these fixed incidences to classify elementary
contractions for all $2^{18}$ choices of diagonals at once.
This classification also settles a projectivization problem
in dimension five.

Every complete toric variety admits a
projective $\Q$-factorial toric model with the same rays
\cite[Theorems~1.1 and~1.3]{FujinoSatoProjectivity}. The
Fujino--Sato conjecture on projectivization
\cite[Conjecture~1.4]{FujinoSatoProjectivity} predicts that if the
original variety is $\Q$-factorial, then one can pass to such a
projective model by a finite sequence of flips, flops, and
anti-flips.

We work over an algebraically closed field. A \emph{contraction}
is a proper surjective morphism $f\colon X\to Y$ of normal
varieties with $f_*\OO_X=\OO_Y$. It is \emph{elementary} if
$\rho(X/Y)=\dim N^1(X/Y)=1$. An \emph{elementary small modification}
is a nontrivial birational map $X\dashrightarrow X^+$ given by
small elementary toric birational contractions $X\to W\leftarrow X^+$,
with both sources complete and $\Q$-factorial. The vertices of the
graph of elementary small modifications are complete simplicial
fans in a fixed lattice. We do not identify fans under lattice
automorphisms, and the birational maps defining the edges induce
the identity on the fixed dense torus.

\begin{theorem}\label{thm:main}
There exists a smooth complete nonprojective toric fivefold $X$
of Picard number $27$ with the following properties.
\begin{enumerate}
\item The connected component of its fan in the graph of
elementary small modifications is an $18$-dimensional cube.
Every vertex is smooth and nonprojective, and every edge is a
$K$-flop.
\item No member of the component admits an elementary
divisorial or fiber-type contraction.
\item The members of the component and a smooth projective
toric fivefold have the same $32$ rays and admit crepant
birational morphisms to a common projective Gorenstein Fano
fivefold. In particular, their anticanonical divisors are nef
and big.
\end{enumerate}
\end{theorem}

Theorem~\ref{thm:main} disproves the Fujino--Sato conjecture
even for smooth toric fivefolds. Every flip, flop, or
anti-flip in the sense of
\cite[Definition~2.2]{FujinoSatoProjectivity} gives an edge
of our graph after identifying the dense tori along the birational
maps. No such sequence starting at $X$ reaches a projective model,
even if we allow singular $\Q$-factorial intermediate models.

The morphisms from the nonprojective fivefolds to the common
Fano model are proper but not projective, so the relative toric
minimal model program for projective morphisms does not apply.

To deduce Theorem~\ref{thm:disconnected}, we remove the
lower caps of the two-layer fans, apply a piecewise linear
change of coordinates, and take a section. The key step is
to lift flips back to the fan. Every geometric flip from any
of the resulting triangulations, including a potential point
deletion or a change on the boundary, lifts to an elementary
contraction (Lemma~\ref{lem:lift}). By Proposition~\ref{prop:cube},
the only possibilities are the eighteen diagonal exchanges.

This is the third paper in a series. We proved the Fujino--Sato
conjecture in dimension three
\cite[Theorem~1.1]{FujinoSatoThreefold} and constructed
a singular toric sevenfold without elementary contractions
\cite{FujinoSatoSevenfold}. Here every fivefold in the
component admits eighteen flops, yet none is projective.
Taking products with projective spaces gives smooth
counterexamples in every dimension at least five
(Remark~\ref{rem:products}). The conjecture remains open
only in dimension four.

Intersecting the fans with the unit sphere also gives a
disconnected flip graph for geodesic triangulations of
$32$ fixed points on $S^4$ (Corollary~\ref{cor:sphere}).

Section~\ref{sec:criterion} recalls Casagrande's criterion for
elementary contractions on smooth complete toric varieties.
Section~\ref{sec:construction} constructs the fans and the
eighteen independent flops, and Section~\ref{sec:anti} gives
their common anticanonical model. Section~\ref{sec:closure}
classifies all elementary contractions. Section~\ref{sec:partner}
proves nonprojectivity, constructs the projective partner with
the same rays, and thus completes the proof of
Theorem~\ref{thm:main}. It also proves Corollary~\ref{cor:sphere}. Section~\ref{sec:flips} proves Theorem~\ref{thm:disconnected}.

The proofs do not rely on computer calculations. We describe
an independent computational check in Remark~\ref{rem:verification}.

\subsection*{AI disclosure}
The authors used ChatGPT (OpenAI) to help develop mathematical
arguments, identify relevant references, and draft and revise
the manuscript. They also used it to write code to check the
classification of elementary contractions and the lists of
geometric flips.

The authors take full responsibility for the correctness,
originality, and integrity of this work.

\subsection*{Acknowledgments}
The first author was partially supported by JSPS KAKENHI Grant Number JP23K20787. The second author was partially supported by JSPS KAKENHI Grant Number JP24K06679.

\section{Elementary contractions in the smooth case}\label{sec:criterion}

We use Casagrande's description of contractible classes on smooth
complete toric varieties. By \cite[Proposition~2.7]{tanaka}, every
contraction from a toric variety to a normal variety is toric for
a suitable toric structure on the target.

Let $\Sigma$ be a smooth complete $n$-dimensional fan and put
$X=X_\Sigma$. We identify rays with their primitive generators,
write $\Sigma(k)$ for its $k$-dimensional cones, and set
$\langle A\rangle=\sum_{u\in A}\R_{\ge0}u$ for
$A\subset\Sigma(1)$, with $\langle\varnothing\rangle=\{0\}$.
A set $P\subset\Sigma(1)$ is a \emph{primitive collection} if
\[
 \langle P\rangle\notin\Sigma,\qquad
 \langle P\setminus\{p\}\rangle\in\Sigma\quad(p\in P).
\]
Its primitive relation is
\begin{equation}\label{eq:wall}
 \sum_{p\in P}p=\sum_{m\in M}b_m m,
 \qquad b_m\in\Z_{>0},
\end{equation}
where $\langle M\rangle\in\Sigma$ is the unique cone whose
relative interior contains $\sum_{p\in P}p$. Here $P\cap M=\varnothing$,
and $M=\varnothing$ when the sum is zero. The relation determines
a numerical class $\gamma$ of $1$-cycles, with
$-K_X\cdot\gamma=|P|-\sum_{m\in M}b_m$.

A nonzero integral numerical class $\gamma$, primitive on its ray,
is \emph{contractible} if there is a nontrivial contraction
$f\colon X\to Y$ such that, for every irreducible curve $C\subset X$,
\[
 f(C)=\{\mathrm{pt}\}\quad\Longleftrightarrow\quad
 [C]\in\R_{\ge0}\gamma.
\]

\begin{remark}\label{lem:projective}
Elementary contractions from $X$ are precisely the contractions of
contractible classes, and they are projective morphisms.
Indeed, if $\rho(X/Y)=1$, the contracted invariant curves have
proportional, nonzero numerical classes. The negative support of
each wall relation spans a cone \cite[Section~6.4]{CLS11}.
Two such classes cannot be negative multiples: both supports of
one relation would then span cones, contrary to the fan axioms.
Thus they all lie in $\R_{>0}\gamma$ for some primitive
integral class $\gamma$.
A Cartier divisor $D$ with $D\cdot\gamma>0$ is $f$-ample by the
relative toric ampleness criterion \cite[Theorem~7.2.11(a)]{CLS11}.
Indeed, over each invariant affine chart of $Y$, the interior
walls of the corresponding subfan give contracted invariant
curves. Positivity on these curves gives strict convexity of
the support function on that subfan.
Hence $f$ is projective and every contracted curve has class in
$\R_{>0}\gamma$. Now \cite[Lemma~2.6]{Casagrande03} applies.
The converse follows from the definition of $\rho(X/Y)$.
\end{remark}

\begin{proposition}[Casagrande's cone extension criterion]
\label{prop:criterion}
Every elementary contraction from $X$ is represented by a primitive
relation \eqref{eq:wall}. Such a relation is contractible if and
only if, for every $L\subset\Sigma(1)\setminus(P\cup M)$,
\begin{equation}\label{eq:extension}
 \langle M\cup L\rangle\in\Sigma
 \quad\Longrightarrow\quad
 \langle M\cup(P\setminus\{p\})\cup L\rangle\in\Sigma
 \quad(p\in P).
\end{equation}
No projectivity assumption on $X$ or on the target is needed.
\end{proposition}

This is \cite[Theorem~2.2]{Casagrande03}, together with
Remark~\ref{lem:projective}.
For the converse, the effectivity required in
\cite[Theorem~2.2]{Casagrande03} follows directly from
\eqref{eq:extension}. Take a maximal cone $\sigma$ containing
$\langle M\rangle$ and put $L=\sigma(1)\setminus(P\cup M)$.
By the ray count in the proof of Corollary~\ref{cor:maximal}(i)
below, the cones on the right of \eqref{eq:extension} are maximal.
Two different omissions give adjacent cones with wall relation
\eqref{eq:wall}, so the class is represented by an invariant curve.
By \cite[Corollary~2.4]{Casagrande03},
the contraction is of fiber type, divisorial, or small according
as $|M|=0$, $|M|=1$, or $|M|\ge2$.

We will use this criterion in both directions. In
Section~\ref{sec:closure} we rule out candidate contractions by
finding cones that violate \eqref{eq:extension}. In
Section~\ref{sec:flips} we verify \eqref{eq:extension} using
the common link of a geometric flip.

\begin{corollary}\label{cor:maximal}
Suppose \eqref{eq:wall} satisfies the cone extension criterion.
Then $|P|\ge2$, and the following conditions hold.
\begin{enumerate}
\item Every $\sigma\in\Sigma(n)$ with $M\subset\sigma(1)$
satisfies $|\sigma(1)\cap P|=|P|-1$.
\item For every $w\in\Sigma(1)\setminus(P\cup M)$,
\[
 \langle M\cup\{w\}\rangle\in\Sigma
 \quad\Longrightarrow\quad
 \langle w,p\rangle\in\Sigma\quad(p\in P).
\]
\end{enumerate}
\end{corollary}
\begin{proof}
For (i), put $k=|\sigma(1)\cap P|$ and
$L=\sigma(1)\setminus(P\cup M)$. The cone on the right of
\eqref{eq:extension} has $n-k+|P|-1$ rays, so $k\ge|P|-1$.
Primitivity gives $k<|P|$. For (ii), apply
\eqref{eq:extension} with $L=\{w\}$ and omit a member of $P$
different from $p$.
\end{proof}

\section{Construction of the fans}\label{sec:construction}

\subsection{Santos's four-dimensional fan}\label{slab:base}

We use the construction in \cite[Section~4]{SantosFew}, recording
its rays, maximal cones, and orientation in lattice coordinates.

Set $a_0=(1,0)$, $a_1=(0,1)$, and $a_2=(-1,-1)$ in $\Z^2$.
Thus $E=\{0,a_0,a_1,a_2\}$ in Theorem~\ref{thm:disconnected}.
All subscripts on $a,h,v,t$ are taken modulo~$3$. In
$\Z^4=\Z^2\oplus\Z^2$, put
\[
 h_i=(a_i,0),\qquad v_j=(0,a_j),\qquad t_{ij}=h_i+v_j.
\]
We call the six rays $h_i,v_j$ \emph{pure} and the nine rays
$t_{ij}$ \emph{mixed}. For each $(i,j)$, subdivide the product cone
$\sigma_{ij}=\langle h_i,h_{i+1},v_j,v_{j+1}\rangle$ in the fan of
$\mathbb P^2\times\mathbb P^2$ into the following six cones:
\begin{equation}\label{eq:base-sets}
\begin{aligned}
 &\langle h_i,t_{ij},t_{i,j+1},t_{i+1,j+1}\rangle,&
 &\langle h_i,t_{ij},t_{i+1,j},t_{i+1,j+1}\rangle,&
 &\langle h_i,h_{i+1},t_{i+1,j},t_{i+1,j+1}\rangle,\\
 &\langle v_j,t_{ij},t_{i+1,j},t_{i+1,j+1}\rangle,&
 &\langle v_j,t_{ij},t_{i,j+1},t_{i+1,j+1}\rangle,&
 &\langle v_j,v_{j+1},t_{i,j+1},t_{i+1,j+1}\rangle.
\end{aligned}
\end{equation}
All faces of the listed cones are included.

These are the cones over Santos's spherical triangulation, up to
an invertible real linear map and positive rescaling of the ray
generators.\footnote{Santos uses
$q_i=(\cos(2\pi i/3),\sin(2\pi i/3))$ and the vectors
$(q_i,0)$, $(0,q_j)$, and $(q_i,q_j)/\sqrt2$.
The map $L\oplus L$, where
$L=\bigl(\begin{smallmatrix}1&1/\sqrt3\\0&2/\sqrt3\end{smallmatrix}\bigr)$,
sends these to $h_i$, $v_j$, and $t_{ij}/\sqrt2$.
Positive rescaling preserves their cones.}
Thus they form a complete simplicial fan $\Theta$ with $15$ rays
and $54$ maximal cones \cite[Section~4]{SantosFew}.
It is smooth: relative to the lattice basis
$(h_i,h_{i+1},v_j,v_{j+1})$, the determinants of the first three
generating matrices in \eqref{eq:base-sets} are $1,-1,1$.
The remaining three follow by interchanging the factors.

Orient the two-dimensional cones of $\Theta$ by
\begin{equation}\label{eq:orientation}
\begin{gathered}
 h_i\longrightarrow h_{i+1},\qquad
 v_j\longrightarrow v_{j+1},\qquad
 t_{ij}\longrightarrow h_i,\qquad
 t_{ij}\longrightarrow v_j,\\
 h_i\longrightarrow t_{i+1,j},\qquad
 v_j\longrightarrow t_{i,j+1},\\
 t_{ij}\longrightarrow t_{i+1,j},\qquad
 t_{ij}\longrightarrow t_{i,j+1},\qquad
 t_{ij}\longrightarrow t_{i+1,j+1}.
\end{gathered}
\end{equation}
By \cite[Theorem~10]{SantosFew}, this orientation is
\emph{locally acyclic}, meaning that it induces a total order
on the rays of each maximal cone, and \emph{rigid}, meaning
that reversing any single edge destroys local acyclicity.
For a locally acyclic orientation, rigidity is equivalent to
\[
 u\to v\quad\Longrightarrow\quad
 \text{there exists }w\text{ with }
 \langle u,w,v\rangle\in\Theta\text{ and }u\to w\to v.
\]
Here an edge means a two-dimensional cone of $\Theta$.

The orders on the first three cones in \eqref{eq:base-sets} are
\begin{equation}\label{eq:base-orders}
\begin{gathered}
 t_{ij}<t_{i,j+1}<h_i<t_{i+1,j+1},\qquad
 t_{ij}<h_i<t_{i+1,j}<t_{i+1,j+1},\\
 h_i<t_{i+1,j}<t_{i+1,j+1}<h_{i+1}.
\end{gathered}
\end{equation}
The other three follow by interchanging the factors.
We call the cones of $\Theta$ \emph{base cones} and use these
orders whenever their generators are ordered.

We use the convention that the support function of an invariant
divisor takes its coefficient as its value at each primitive ray.
Let $H\colon\R^4\to\R$ be the anticanonical support function on
$\Theta$, so $H(u)=1$ for every primitive ray generator $u$.
For
\[
 x=\alpha h_i+\beta h_{i+1}+\gamma v_j+\delta v_{j+1}
 \in\sigma_{ij},\qquad \alpha,\beta,\gamma,\delta\ge0,
\]
put $s_h=\alpha+\beta$ and $s_v=\gamma+\delta$. Then
\[
 H(x)=\max\{s_h,s_v\},\qquad H(x)>0\quad(x\ne0),
\]
by \eqref{eq:base-sets}.

\begin{remark}\label{rem:base-flops}
The nine relations
\[
 t_{i,j+1}+t_{i+1,j}=t_{ij}+t_{i+1,j+1}
 \qquad (i,j\in\Z/3\Z)
\]
correspond to the nine flips of Santos's initial spherical
triangulation \cite[Proposition~11]{SantosFew}.
By \eqref{eq:base-sets} and Proposition~\ref{prop:criterion},
they give independent flops on $X_\Theta$, modifying the
subdivisions of distinct $\sigma_{ij}$ without changing their
boundaries. The resulting $2^9$ fans are not closed under
elementary small modifications. Indeed, after the flop for
$(i,j)=(0,2)$, the maximal cones containing
$\langle h_0,t_{10}\rangle$ are
\[
 \langle h_0,t_{10},t_{00},x\rangle,\qquad
 \langle h_0,t_{10},h_1,x\rangle,
 \qquad x\in\{t_{11},t_{12}\}.
\]
Thus $h_1+t_{00}=h_0+t_{10}$ gives another flop.
Before the exchange, the maximal cone
$\langle h_0,t_{10},t_{02},t_{12}\rangle$ contained neither
$h_1$ nor $t_{00}$, so Corollary~\ref{cor:maximal}(i) ruled
out this flop. This motivates the five-dimensional construction below.
\end{remark}

\subsection{The two-layer fan}\label{slab:construction}

We adapt the prism construction of \cite[Section~3]{SantosFew}
to the lattice setting. Write
$(x,z)\in\R^4\oplus\R$, set $H(x,z)=H(x)$, and take the rays
\[
 u^0=(u,0),\qquad u^1=(u,1)\quad(u\in\Theta(1)),\qquad
 e_-=(0,-1),\quad e_+=(0,1)
\]
in $\Z^5=\Z^4\oplus\Z$.
For each maximal base cone $\sigma=\langle u_0,u_1,u_2,u_3\rangle$
with $u_0<u_1<u_2<u_3$, take the lower and upper \emph{cap cones}
\[
 \langle u_0^0,u_1^0,u_2^0,u_3^0,e_-\rangle,\qquad
 \langle u_0^1,u_1^1,u_2^1,u_3^1,e_+\rangle,
\]
and the four \emph{staircase cones}
\[
 \big\langle u_0^0,\ldots,u_r^0,u_r^1,\ldots,u_3^1\big\rangle,
 \qquad 0\le r\le3.
\]
We call $u_r$ the \emph{cutoff}; it is the only base ray whose
two lifts both occur in the $r$th staircase cone.

For $x=\sum_{k=0}^3\lambda_k u_k\in\sigma$, with $\lambda_k\ge0$,
we have $H(x)=\sum_{k=0}^3\lambda_k$, and the $r$th staircase
cone is given by
\[
 \sum_{k=r+1}^3\lambda_k\le z\le\sum_{k=r}^3\lambda_k.
\]
Thus these cones cover $0\le z\le H(x)$; their sections at
$H=1$ give the staircase triangulation of a tetrahedron times
an interval. The caps cover $z\le0$ and $z\ge H(x)$.
On a common face of two base cones, the orders restrict to the
same order, so the staircase subdivisions also coincide there.
We obtain a complete fan $\Sigma_0$ with $2\cdot15+2=32$ rays
and $6\cdot54=324$ maximal cones.
It is smooth: in a staircase cone, the lattice column operation
$u_r^1-u_r^0=e_+$ reduces its generators to a basis from
$\Theta$ together with $e_+$. In a cap use the pole directly.

\subsection{The eighteen independent flops}\label{slab:moves}

For each $(i,j)$ put
\[
 a=t_{ij},\qquad b=t_{i,j+1},\qquad
 c=t_{i+1,j},\qquad d=t_{i+1,j+1}.
\]
At each height $\ell\in\{0,1\}$ these generators form a
parallelogram with relation $b^\ell+c^\ell=a^\ell+d^\ell$.
We call these eighteen parallelograms \emph{squares}, with
\emph{diagonals} $\langle a^\ell,d^\ell\rangle$ and
$\langle b^\ell,c^\ell\rangle$. Initially,
$\langle a^\ell,d^\ell\rangle\in\Sigma_0$.

\begin{lemma}\label{lem:diagonals}
The eight maximal cones of $\Sigma_0$ containing
$\langle a^\ell,d^\ell\rangle$ are
\[
 \langle a^\ell,d^\ell,b^\ell,x,y\rangle,\qquad
 \langle a^\ell,d^\ell,c^\ell,x,y\rangle,
\]
where $x$ and $y$ independently range over the following sets:
\[
\begin{array}{c|cc}
 \ell & x & y\\ \hline
 0 & \{h_i^0,v_j^0\} & \{d^1,e_-\}\\
 1 & \{h_i^1,v_j^1\} & \{a^0,e_+\}
\end{array}
\]
The primitive relation $b^\ell+c^\ell=a^\ell+d^\ell$ defines
an elementary $K$-flop replacing these eight cones by
\[
 \langle b^\ell,c^\ell,a^\ell,x,y\rangle,\qquad
 \langle b^\ell,c^\ell,d^\ell,x,y\rangle.
\]
The eighteen flops are independent and give $2^{18}$ distinct
smooth complete fans with $32$ rays and Picard number $27$.
For every choice of diagonals, the maximal cones containing
each chosen diagonal are given by the corresponding list above.
\end{lemma}

\begin{proof}
The maximal base cones containing $\langle a,d\rangle$ are
\[
 \langle a,b,h_i,d\rangle,\quad
 \langle a,h_i,c,d\rangle,\quad
 \langle a,c,v_j,d\rangle,\quad
 \langle a,v_j,b,d\rangle,
\]
with their generators in increasing order. Hence
$\langle a^0,d^0\rangle$ occurs only in the lower caps and the
staircase cones with cutoff $d$; similarly,
$\langle a^1,d^1\rangle$ occurs only in the upper caps and those
with cutoff $a$. This gives the first list of eight cones.

For each $(x,y)$, the two cones share the wall
$\langle a^\ell,d^\ell,x,y\rangle$, with wall relation
$b^\ell+c^\ell=a^\ell+d^\ell$.
The primitive collection $P=\{b^\ell,c^\ell\}$ and
$M=\{a^\ell,d^\ell\}$ satisfy \eqref{eq:extension}, by the list.
Proposition~\ref{prop:criterion} therefore gives an elementary
small contraction. Its opposite subdivision is the second
displayed list. This replacement preserves the union of the eight
cones and its boundary subdivision, and the same criterion applies
to the reverse relation. The new cones are unimodular, since
$c^\ell=a^\ell+d^\ell-b^\ell$ replaces a basis vector with
coefficient $\pm1$.
Let $D$ be the invariant prime divisor corresponding to
$a^\ell$. By the two wall relations, $D$ has degree $-1$ on
the contracted invariant curves and its strict transform $D^+$
has degree $1$ on those of the opposite contraction. Hence
$-D$ and $D^+$ are relatively ample.
Finally, $-K\cdot\gamma=2-2=0$, so this is a $K$-flop.

By \eqref{eq:base-sets}, each maximal cone of $\Theta$ contains
at most one of the nine diagonals
$\langle t_{ij},t_{i+1,j+1}\rangle$.
No maximal cone of $\Sigma_0$ contains both
$\langle a^0,d^0\rangle$ and $\langle a^1,d^1\rangle$, since
at most one base ray has both lifts in such a cone.
Thus the eighteen sets of eight maximal cones are pairwise disjoint.

Fix a square and put
\[
 q=a^\ell+d^\ell=b^\ell+c^\ell
 \in\operatorname{relint}\langle a^\ell,d^\ell\rangle
 \cap\operatorname{relint}\langle b^\ell,c^\ell\rangle.
\]
For $\sigma\in\Sigma_0$, the fan axioms give
\[
 q\in\sigma\quad\Longleftrightarrow\quad
 \langle a^\ell,d^\ell\rangle\subseteq\sigma.
\]
No maximal cone replaced at another square contains $q$.
Since each replacement preserves its support, none of its new
cones contains $q$ either. Thus no other flop adds or removes
a maximal cone containing either diagonal of the fixed square.
The eighteen flops are therefore independent, and the displayed
lists remain valid after every combination of them.
Their diagonal choices distinguish $2^{18}$ fans, all smooth
and complete with Picard number $32-5=27$.
\end{proof}

Write $\Sigma_\varepsilon$ for the fan determined by
$\varepsilon\in\{0,1\}^{18}$ and put
$X_\varepsilon=X_{\Sigma_\varepsilon}$.
These fans and the displayed flops form a cube in the graph of
elementary small modifications. In Section~\ref{sec:closure}
we will show that it is an entire connected component.

We record the incidences valid for every $\varepsilon$.
\begin{enumerate}
\item Each removed cone contains the old diagonal, and each
added cone contains the new one. Hence a cone $\sigma\in\Sigma_0$
containing none of
$\langle t_{ij}^\ell,t_{i+1,j+1}^\ell\rangle$
for $i,j\in\Z/3\Z$ and $\ell\in\{0,1\}$ belongs to every
$\Sigma_\varepsilon$. We call such a cone \emph{fixed}.
\item For distinct $u,v\in\Theta(1)$,
\[
 \langle u^0,v^1\rangle\in\Sigma_\varepsilon
 \quad\Longleftrightarrow\quad u\to v.
\]
Moreover, $\langle u^0,u^1\rangle\in\Sigma_\varepsilon$ for
every $u\in\Theta(1)$.
\item For $u\in\Theta(1)$ and $\ell\in\{0,1\}$,
\[
 \langle e_-,u^\ell\rangle\in\Sigma_\varepsilon
 \ \Longleftrightarrow\ \ell=0,\qquad
 \langle e_+,u^\ell\rangle\in\Sigma_\varepsilon
 \ \Longleftrightarrow\ \ell=1.
\]
Also,
$\langle h_i^\ell,v_j^{\ell'}\rangle\notin\Sigma_\varepsilon$
for all $i,j,\ell,\ell'$.
\end{enumerate}
Assertion (i) follows from Lemma~\ref{lem:diagonals}.
Since each flop changes only the diagonal of a square
among the two-dimensional cones, it suffices to verify
(ii) and (iii) for $\Sigma_0$.
Assertion (ii) follows from the staircase subdivision.
The assertions concerning $e_-$ and $e_+$ follow from
the description of the cap cones.
Finally, since $t_{ij}=h_i+v_j$,
we have $\langle h_i,v_j\rangle\notin\Theta$,
and hence
$\langle h_i^\ell,v_j^{\ell'}\rangle\notin\Sigma_0$.

\section{The common anticanonical model}\label{sec:anti}

Let $T=\conv\{a_0,a_1,a_2\}$ and let
$g_T(x)=\inf\{s\ge0\mid x\in sT\}$ be its gauge.
Since $g_T(\alpha a_i+\beta a_{i+1})=\alpha+\beta$ for
$\alpha,\beta\ge0$, the function of Section~\ref{slab:base} satisfies
\[
 H(x,y)=\max\{g_T(x),g_T(y)\},
 \qquad (x,y)\in\R^2\oplus\R^2.
\]
Explicitly, for $(s,t)\in\R^2$ we have
\[
 g_T(s,t)=\max\{s+t,s-2t,-2s+t\}.
\]
Thus $H$ is the gauge of $B=T\times T$. Each of the six linear
forms in this maximum acts on one factor and takes the values
$1,1,-2$ on its three vertices, in some order.

In our convention for support functions, convexity corresponds
to nefness \cite[\S6]{CLS11}.

\begin{proposition}\label{prop:anti}
On every $\Sigma_\varepsilon$, the support function of
$-K_{X_\varepsilon}$ is
\begin{equation}\label{eq:height}
 F(x,y,z)=\max\{H(x,y)-z,H(x,y),z\}.
\end{equation}
Its fan of linearity defines a projective Gorenstein Fano
fivefold $Z$, and the induced morphisms
$f_\varepsilon\colon X_\varepsilon\to Z$ are crepant.
In particular, $-K_{X_\varepsilon}$ is nef and big.
\end{proposition}

\begin{proof}
The function $F$ is convex and integral piecewise linear, with
\[
 F=
 \begin{cases}
 H-z,&z\le0,\\
 H,&0\le z\le H,\\
 z,&z\ge H.
 \end{cases}
\]
It is linear on every cone of $\Sigma_0$ and takes the value
$1$ on each primitive ray generator.
For each flop in Lemma~\ref{lem:diagonals},
the linear form defining $F$ on
$\langle a^\ell,d^\ell,b^\ell,x,y\rangle$
takes the value $1$ at
$c^\ell=a^\ell+d^\ell-b^\ell$. Hence $F$ is linear on
$\langle a^\ell,b^\ell,c^\ell,d^\ell,x,y\rangle$ and on
both its subdivisions. Thus $F$ is the anticanonical support
function on every $\Sigma_\varepsilon$.

We record a property of $H$ that will allow us to take a section
in Section~\ref{sec:section} and to control the signs of the
lifted relation in the proof of Lemma~\ref{lem:lift}.
On the projection to $\R^4$ of each cone of $\Sigma_\varepsilon$,
one of the six facet forms of $B$ agrees with $H$.
This holds initially because each projected cone lies in a cone
of $\Theta$. In a square exchange the same form takes value $1$
at the fourth projected vertex by $c=a+d-b$. It therefore agrees
with $H$ on the entire projected cone, by convexity of $H$.

Consider the polytope
\[
Q:= \{F\le1\}
 =\{H\le1,\ H-1\le z\le1\}
 =\conv\bigl((T\times T)\times\{0,1\}\ \cup\ \{e_-\}\bigr),
\]
with the origin in its interior. Let $\Sigma_Z$ be the fan
of cones over its faces. Its primitive ray generators are
\[
 \Sigma_Z(1)=\{t_{ij}^0,t_{ij}^1\mid i,j\in\Z/3\Z\}\cup\{e_-\}.
\]
On $\Sigma_Z$, the function $F$ is integral and strictly
convex, with value $1$ on every primitive ray generator.
Thus $-K_Z$ is Cartier and ample.
Every $\Sigma_\varepsilon$ refines $\Sigma_Z$, giving a proper
birational toric morphism $f_\varepsilon\colon X_\varepsilon\to Z$.
The equality of support functions gives
\[
 -K_{X_\varepsilon}=f_\varepsilon^*(-K_Z).
\]
This proves crepancy, nefness, and bigness.
\end{proof}

\section{Exhaustion of elementary contractions}\label{sec:closure}

Fix $\varepsilon\in\{0,1\}^{18}$. By Section~\ref{sec:criterion}, every elementary
contraction from $X_\varepsilon$ has a primitive relation
\begin{equation}\label{eq:contraction-relation}
 \sum_{p\in P}p=\sum_{m\in M}b_m m,
 \qquad b_m\in\Z_{>0}.
\end{equation}
We exclude $|M|\le1$ and then $|P|\ge3$. Nefness of
$-K_{X_\varepsilon}$ reduces the remaining relations to
$p+q=m_1+m_2$.

Corollary~\ref{cor:maximal} gives
$|P\cap\sigma(1)|=|P|-1$ for every
$\sigma\in\Sigma_\varepsilon(5)$ with $M\subset\sigma(1)$, and
\begin{equation}\label{eq:missing-edge}
 \langle M\cup\{w\}\rangle\in\Sigma_\varepsilon,\quad
 w\notin P\cup M
 \quad\Longrightarrow\quad
 \langle w,p\rangle\in\Sigma_\varepsilon
 \quad\text{for every }p\in P.
\end{equation}
We apply these conditions to fixed cones, so the exclusions hold
for every $\varepsilon$.
The cyclic shifts of the two indices and the interchange of
the factors preserve $\Sigma_0$ and permute the eighteen squares.
They preserve the set of fixed cones and permute the fans
$\Sigma_\varepsilon$. All reductions by symmetry below are made
in this family.

\subsection{Fiber type and divisorial type}

\paragraph{\emph{Fiber type}.}

Suppose $M=\varnothing$.
If some $p\in P$ has nonzero height, then
$\sum_{p\in P}p=0$ implies $e_-\in P$.
Since
\[
 e_+=-e_-=\sum_{p\in P\setminus\{e_-\}}p
 \in\langle P\setminus\{e_-\}\rangle
 \in\Sigma_\varepsilon,
\]
we have $e_+\in P$.
By primitivity, $P=\{e_-,e_+\}$.
Otherwise every $p\in P$ has height zero.
In these two cases, respectively, the fixed maximal cones
\[
\begin{gathered}
 \langle h_0^0,t_{00}^0,t_{10}^0,t_{10}^1,t_{11}^1\rangle,\\
 \langle h_0^1,h_1^1,t_{10}^1,t_{11}^1,e_+\rangle
\end{gathered}
\]
contain no member of $P$, contradicting
Corollary~\ref{cor:maximal}(i).

\paragraph{\emph{Divisorial type}.}
Suppose $M=\{m\}$. In the following table,
$\langle\{m\}\cup A_s\rangle$ is a fixed maximal cone.
This follows directly from \eqref{eq:base-sets} and the
staircase construction.
\begin{center}
\small
\renewcommand{\arraystretch}{1.4}\setlength{\tabcolsep}{5pt}
\begin{tabular}{@{}llll@{}}
\toprule
$m$ & $A_1$ & $A_2$ & $A_3$\\
\midrule
$h_0^0$ & $t_{00}^0,\,t_{10}^0,\,t_{10}^1,\,t_{11}^1$ & $h_2^0,\,t_{01}^0,\,t_{02}^0,\,h_0^1$ & $t_{11}^0,\,t_{12}^0,\,h_1^1,\,t_{12}^1$\\
$t_{00}^0$ & $h_2^0,\,t_{01}^0,\,h_0^1,\,t_{01}^1$ & $h_0^0,\,t_{10}^0,\,t_{10}^1,\,t_{11}^1$ & $v_0^0,\,v_2^0,\,t_{20}^0,\,v_0^1$\\
$h_0^1$ & $h_2^0,\,t_{02}^0,\,t_{00}^1,\,t_{02}^1$ & $h_0^0,\,t_{00}^0,\,t_{01}^0,\,t_{11}^1$ & $h_1^1,\,t_{10}^1,\,t_{12}^1,\,e_+$\\
$t_{00}^1$ & $h_2^0,\,t_{20}^0,\,t_{22}^0,\,h_2^1$ & $t_{00}^0,\,t_{02}^0,\,h_0^1,\,t_{10}^1$ & $v_0^1,\,v_2^1,\,t_{20}^1,\,e_+$\\
$e_+$ & $h_0^1,\,h_1^1,\,t_{10}^1,\,t_{11}^1$ & $v_0^1,\,v_1^1,\,t_{01}^1,\,t_{21}^1$ &\\
\bottomrule
\end{tabular}
\end{center}
For each of the first four rows, $A_1,A_2,A_3$ are pairwise
disjoint. Corollary~\ref{cor:maximal}(i) gives
\[
 3(|P|-1)=\sum_{s=1}^3|P\cap A_s|\le |P|,
\]
contrary to $|P|\ge2$. Cyclic shifts and interchange of the
factors cover all nonpole rays.
For $m=e_-$, the relation is impossible because every other ray
has nonnegative height. For $m=e_+$, the last row gives
$2(|P|-1)\le |P|$, hence $P=\{p,q\}$.
Write $p=(u,\alpha)$ and $q=(v,\beta)$.
The relation $p+q=b_m e_+$ implies $u+v=0$.
Since $\Theta$ has no pair of opposite rays,
we have $u=v=0$.
However, $e_-$ is the only ray other than $e_+$
whose projection to $\R^4$ is zero, a contradiction.

\subsection{Invariant planes and small contractions}

A small contraction with $|P|\ge3$ would contract a line in
a torus-invariant plane by \cite[Corollary~2.4]{Casagrande03}.
The next lemma shows that the class of every such line has
only one negative coefficient, which rules out smallness.
We write $V(\tau)$ for the orbit closure associated with a cone $\tau$.

\begin{lemma}\label{lem:invariant-planes}
Exactly twenty-four torus-invariant surfaces in $X_\varepsilon$
are isomorphic to $\mathbb P^2$.
Up to interchanging the factors by
$h_i^\ell\leftrightarrow v_i^\ell$ and
$t_{ij}^\ell\leftrightarrow t_{ji}^\ell$,
they are the orbit closures $V(\tau)$ with
\[
 \tau=\langle h_i^\ell,h_{i+1}^\ell,y\rangle,\qquad
 y\in
 \begin{cases}
  \{e_-,h_{i+1}^1\},&\ell=0,\\
  \{h_i^0,e_+\},&\ell=1.
 \end{cases}
\]
A line in $V(\tau)$ has numerical class given by
\begin{equation}\label{eq:plane-line}
 \sum_{j=0}^2t_{i+1,j}^\ell=3h_{i+1}^\ell,
\end{equation}
with the analogous relation after factor exchange.
\end{lemma}

\begin{proof}
For a fan $\Phi$ and a cone $\tau\in\Phi$, put
\[
 n_\Phi(\tau)
 =\#\left\{\sigma\in\Phi\,\left|\,\sigma\text{ is maximal and }\tau\subseteq\sigma\right.\right\}.
\]
For $\tau\in\Sigma_\varepsilon(3)$, smoothness gives
$V(\tau)\simeq\mathbb P^2$ if and only if
$n_{\Sigma_\varepsilon}(\tau)=3$.
By \eqref{eq:base-sets}, for $\eta\in\Theta(2)$,
\begin{equation}\label{eq:base-count}
 n_\Theta(\eta)=
 \begin{cases}
  3,&\eta=\langle h_i,h_{i+1}\rangle
       \text{ or }\langle v_j,v_{j+1}\rangle,\\
  4,&\eta=\langle t_{ij},t_{i+1,j+1}\rangle,\\
  5,&\text{otherwise}.
 \end{cases}
\end{equation}
Consider first $\Sigma_0$ and $\tau\in\Sigma_0(3)$.
Let $\eta\in\Theta$ be the image of
$\tau$ under the projection
$\R^5\to\R^4$.
Then $\dim\eta=2$ if and only if $\tau$ contains
$e_-$, $e_+$, or $\langle u^0,u^1\rangle$
for some $u\in\Theta(1)$.
In this case, each maximal cone containing $\eta$
gives exactly one maximal cone containing $\tau$.
Hence $n_{\Sigma_0}(\tau)=n_\Theta(\eta)$.
Otherwise, $\dim\eta=3$, so $\eta$ is contained
in exactly two maximal cones of $\Theta$.
Each supplies
at least two maximal cones containing $\tau$: a cap and a staircase
cone when all heights agree, or two cutoffs when they differ.
Thus $n_{\Sigma_0}(\tau)\ge2\cdot2=4$ in this case.
The listed cones are therefore exactly those with
$n_{\Sigma_0}(\tau)=3$.

We compare $\Sigma_\varepsilon$ with $\Sigma_0$ using the
independent replacements in Lemma~\ref{lem:diagonals}.
A three-dimensional cone containing a chosen diagonal has
$n_{\Sigma_\varepsilon}(\tau)=4$ by that lemma.
Every other three-dimensional cone is fixed.
For such a cone $\tau$, a flop changes the number
of maximal cones containing $\tau$ if and only if
$\tau=\langle q,x,y\rangle$, where
$q\in\{a^\ell,b^\ell,c^\ell,d^\ell\}$ and
$x,y$ are as in Lemma~\ref{lem:diagonals}.
Among the eight maximal cones before and after the flop,
the numbers of maximal cones containing $\tau$
are as follows:
\[
 \begin{array}{c|cc}
  q&\text{before}&\text{after}\\ \hline
  a^\ell,\ d^\ell&2&1\\
  b^\ell,\ c^\ell&1&2
 \end{array}
\]

If $y$ is a pole, then the projection $\eta$ of
$\tau$ is a two-dimensional cone generated by
one pure ray and one mixed ray. Thus, by \eqref{eq:base-count},
we have $n_{\Sigma_0}(\tau)=n_\Theta(\eta)=5$.
For $x=h_i^\ell$, we may write
$q=t_{ij}^\ell$ or $t_{i+1,j}^\ell$.
Only the flops corresponding to $(i,j-1)$ and $(i,j)$
at height $\ell$ can change the number of maximal
cones containing $\tau$.
The ray $q$ corresponds to $b^\ell$ and $a^\ell$,
respectively, in the former case, and to $d^\ell$
and $c^\ell$, respectively, in the latter case.
Thus at most one flop decreases the number, and
\[
 n_{\Sigma_\varepsilon}(\tau)\ge5-1=4.
\]
The case $x=v_j^\ell$ follows by interchanging
the factors.

If $y$ is not a pole, then
Lemma~\ref{lem:diagonals} gives
\[
 y=
 \begin{cases}
  d^1=t_{i+1,j+1}^1,&\ell=0,\\
  a^0=t_{ij}^0,&\ell=1.
 \end{cases}
\]
The unique pure lift $x$ in $\tau$ determines $\ell$.
The unique ray of the other height is then $y$, which determines
$(i,j)$ by the displayed formula.
Hence at most one of the eighteen flops changes
the number of maximal cones containing $\tau$.
By the above table, it suffices to consider
$q\in\{a^\ell,d^\ell\}$.

If $\dim\eta=2$, then
\[
 \tau=\langle d^0,x,d^1\rangle
 \quad\text{or}\quad
 \tau=\langle a^1,x,a^0\rangle.
\]
Since $\eta$ is generated by one pure ray and one mixed ray,
we have
\[
 n_{\Sigma_0}(\tau)=n_\Theta(\eta)=5
\]
by \eqref{eq:base-count}.

If $\dim\eta=3$, then
\[
 \tau=
 \begin{cases}
  \langle a^0,x,d^1\rangle,&\ell=0,\\
  \langle d^1,x,a^0\rangle,&\ell=1.
 \end{cases}
\]
In both cases, $\tau=\langle a^0,x,d^1\rangle$.
By interchanging the factors, we may assume
$x=h_i^\ell$.
The two maximal cones of $\Theta$ containing
$\eta=\langle a,h_i,d\rangle$ have the orders
$a<b<h_i<d$ and $a<h_i<c<d$.
The possible cutoffs of the staircase cones
containing $\tau$ are as follows:
\[
\begin{array}{c|cc}
 \text{order} & x=h_i^0 & x=h_i^1\\ \hline
 a<b<h_i<d & h_i,d & a,b,h_i\\
 a<h_i<c<d & h_i,c,d & a,h_i
\end{array}
\]
Thus $n_{\Sigma_0}(\tau)=2+3=5$.

In either case, we have
\[
 n_{\Sigma_\varepsilon}(\tau)\ge5-1=4.
\]
Each cone $\tau$ listed in the lemma contains at least two
lifts of pure rays, whereas every maximal cone replaced by
a flop in Lemma~\ref{lem:diagonals} contains only
one such lift. Hence
\[
 n_{\Sigma_\varepsilon}(\tau)=n_{\Sigma_0}(\tau)=3.
\]

For each listed $\tau$, its three containing maximal cones are
\[
 \langle h_i^\ell,h_{i+1}^\ell,y,
             t_{i+1,j}^\ell,t_{i+1,j+1}^\ell\rangle,
 \qquad j\in\Z/3\Z.
\]
Their wall relations give \eqref{eq:plane-line}.
\end{proof}

Suppose a small contraction has $|P|\ge3$, and let $\gamma$
be its class. By \cite[Corollary~2.4]{Casagrande03}, the restriction
to $V(\langle M\rangle)$ is a $\mathbb P^{|P|-1}$-bundle over
its image. A fiber over a torus-fixed point contains a
torus-invariant plane. By Lemma~\ref{lem:invariant-planes}, the
class of a line $C$ in this plane has only one negative coefficient.
Since $C$ is contracted,
\[
 [C]\in\R_{>0}\gamma\quad\Longrightarrow\quad |M|=1,
\]
contrary to smallness. Thus every small contraction has $|P|=2$.

\subsection{Small relations with two positive rays}
Let $\gamma$ be the class of a small contraction with $P=\{p,q\}$.
By Proposition~\ref{prop:anti},
\[
 0\le -K_{X_\varepsilon}\cdot\gamma
      =2-\sum_{m\in M}b_m.
\]
Since $|M|\ge2$ and $b_m\in\Z_{>0}$, this forces
\[
 M=\{m_1,m_2\},\qquad b_{m_1}=b_{m_2}=1,\qquad
 p+q=m_1+m_2.
\]
In particular, the contraction is $K$-trivial.

Recall that $E=\{0,a_0,a_1,a_2\}$ in Theorem~\ref{thm:disconnected}.
Since the ten vectors
\[
 0,\quad a_i,\quad 2a_i,\quad -a_i
 \qquad (i=0,1,2)
\]
are distinct, for $x,y,x',y'\in E$ we have
\[
 x+y=x'+y'
 \quad\Longrightarrow\quad
 (x',y')=(x,y)\ \text{or}\ (y,x).
\]
Write
\[
\begin{aligned}
 p&=(x_1,x_2,x_3),&
 q&=(y_1,y_2,y_3),\\
 m_1&=(x'_1,x'_2,x'_3),&
 m_2&=(y'_1,y'_2,y'_3),
\end{aligned}
\]
where $x_i,y_i,x'_i,y'_i\in E$ for $i=1,2$ and
$x_3,y_3,x'_3,y'_3\in\Z$.
Then $p+q=m_1+m_2$ implies
\begin{equation}\label{eq:component-pairs}
 (x'_i,y'_i)=(x_i,y_i)\ \text{or}\ (y_i,x_i)
 \qquad (i=1,2).
\end{equation}
We first assume that none of the four rays is a pole.
Since $x_3,y_3,x'_3,y'_3\in\{0,1\}$, we also have
\[
 (x'_3,y'_3)=(x_3,y_3)\ \text{or}\ (y_3,x_3).
\]

\paragraph{Case 1.}
\emph{All four rays have the same height $\ell\in\{0,1\}$.}

By interchanging $m_1$ and $m_2$ if necessary, we have
\[
\begin{aligned}
 p&=(x_1,x_2,\ell),&
 q&=(y_1,y_2,\ell),\\
 m_1&=(x_1,y_2,\ell),&
 m_2&=(y_1,x_2,\ell).
\end{aligned}
\]
Since the four rays are distinct, we have
$x_1\ne y_1$ and $x_2\ne y_2$.

If all four rays are mixed, we may write
\[
 \{x_1,y_1\}=\{a_i,a_{i+1}\},\qquad
 \{x_2,y_2\}=\{a_j,a_{j+1}\}.
\]
Hence the relation is
\[
 t_{ij}^\ell+t_{i+1,j+1}^\ell
 =t_{i,j+1}^\ell+t_{i+1,j}^\ell
\]
or its reverse. These are precisely the relations
in Lemma~\ref{lem:diagonals}.

If at least one of the four rays is pure, then,
by interchanging the factors, we may assume that
$0\in\{x_2,y_2\}$.
If $0\in\{x_1,y_1\}$, then one of the four vectors
is $(0,0,\ell)$.
This is impossible since it is either the zero vector
or $e_+$.
Hence $0\notin\{x_1,y_1\}$.
Thus we may write
\[
 \{x_1,y_1\}=\{a_i,a_{i+1}\},\qquad
 \{x_2,y_2\}=\{0,a_j\}.
\]
Hence the relation is
\[
 h_i^\ell+t_{i+1,j}^\ell
 =h_{i+1}^\ell+t_{ij}^\ell
\]
or its reverse.
By \eqref{eq:base-sets}, we have
\[
 \langle h_i,t_{i+1,j}\rangle\in\Theta,\qquad
 \langle h_{i+1},t_{ij}\rangle\notin\Theta.
\]
Since the flops do not change two-dimensional cones
containing a pure ray, the condition
$\langle M\rangle\in\Sigma_\varepsilon$ implies
\[
 M=\{h_i^\ell,t_{i+1,j}^\ell\},\qquad
 P=\{h_{i+1}^\ell,t_{ij}^\ell\}.
\]
The fixed maximal cones
\[
\begin{aligned}
 \sigma_0&=\langle h_i^0,t_{i+1,j}^0,t_{i+1,j}^1,
                      t_{i+1,j+1}^1,h_{i+1}^1\rangle,\\
 \sigma_1&=\langle t_{ij}^0,h_i^0,h_i^1,
                      t_{i+1,j}^1,t_{i+1,j+1}^1\rangle
\end{aligned}
\]
satisfy $\langle M\rangle\subseteq\sigma_\ell$ and
$P\cap\sigma_\ell(1)=\varnothing$, contradicting
Corollary~\ref{cor:maximal}(i).

\medskip

\paragraph{Case 2.}
\emph{Both $P$ and $M$ consist of one ray of height $0$
and one ray of height $1$}.
We may assume that $x_3=x'_3=0$ and $y_3=y'_3=1$.
Since $m_1\ne p$, we have
$(x'_1,x'_2)\ne(x_1,x_2)$.
We distinguish the following two cases:
\[
\begin{array}{ll}
 \text{Case 2-1:}&(x'_1,x'_2)=(y_1,y_2),\\
 \text{Case 2-2:}&(x'_1,x'_2)\ne(y_1,y_2).
\end{array}
\]

\medskip

\paragraph{Case 2-1.}
\emph{$(x'_1,x'_2)=(y_1,y_2)$}.
Set $u=(x'_1,x'_2)$ and $v=(y'_1,y'_2)$. By the
incidence rule in Section~\ref{slab:moves}, we have
\[
 M=\{u^0,v^1\},\qquad P=\{v^0,u^1\},\qquad u\to v.
\]
Rigidity gives
$\langle u,w,v\rangle\in\Theta$ with $u\to w\to v$.
The staircase construction then gives
\[
 \tau_0=\langle u^0,w^0,v^1\rangle\in\Sigma_0,\qquad
 \tau_1=\langle u^0,w^1,v^1\rangle\in\Sigma_0.
\]
The only initial square diagonals they could contain are
$\langle u^0,w^0\rangle$ and $\langle w^1,v^1\rangle$,
respectively. Since a maximal base cone contains at most one
initial diagonal, at least one of $\tau_0,\tau_1$ is fixed.
But
\[
 \langle w^0,u^1\rangle\notin\Sigma_\varepsilon,\qquad
 \langle w^1,v^0\rangle\notin\Sigma_\varepsilon.
\]
Either fixed cone contradicts \eqref{eq:missing-edge}.

\medskip

\paragraph{Case 2-2.}
\emph{$(x'_1,x'_2)\ne(y_1,y_2)$}.
Since $m_1\ne p$, we have
$(x'_1,x'_2)\ne(x_1,x_2)$.
Thus \eqref{eq:component-pairs} implies
\[
 x'_1\ne y'_1,\qquad x'_2\ne y'_2.
\]
Moreover, we have
\[
\begin{aligned}
 P&=\{(x'_1,y'_2,0),(y'_1,x'_2,1)\}\\
 &\quad\text{or}\\
 P&=\{(y'_1,x'_2,0),(x'_1,y'_2,1)\}.
\end{aligned}
\]

Put $u=(x'_1,x'_2)$ and $v=(y'_1,y'_2)$.
Since $\langle u^0,v^1\rangle\in\Sigma_\varepsilon$,
we have $u\to v$.
By \eqref{eq:orientation}, the only orientations
for which both components of $u$ and $v$ differ are
\[
 h_i\to t_{i+1,j},\qquad
 v_j\to t_{i,j+1},\qquad
 t_{ij}\to t_{i+1,j+1}.
\]
Thus, by interchanging the factors and changing
the indices, we may assume that
\[
 M=\{h_i^0,t_{i+1,j}^1\}
 \quad\text{or}\quad
 M=\{t_{i,j-1}^0,t_{i+1,j}^1\}.
\]

In the first case, we have
\[
 P=\{h_{i+1}^0,t_{ij}^1\}
 \quad\text{or}\quad
 P=\{t_{ij}^0,h_{i+1}^1\}.
\]
In the second case, we have
\[
 P=\{t_{ij}^0,t_{i+1,j-1}^1\}
 \quad\text{or}\quad
 P=\{t_{i+1,j-1}^0,t_{ij}^1\}.
\]
The latter two possibilities are equivalent
under interchange of the factors, with the new indices
$(i',j')=(j-1,i+1)$.

For each of the three possibilities, we choose a ray
$w\notin P\cup M$ as in the following table.
The last column gives the ray $q\in P$ of height $1$.
We show that $\langle M\cup\{w\}\rangle$ is a fixed cone
and $\langle w,q\rangle\notin\Sigma_\varepsilon$.
\[
\setlength{\arraycolsep}{4pt}
\begin{array}{c|c|c|c}
 M & P & w & q\\ \hline
 \{h_i^0,t_{i+1,j}^1\}
   &\{h_{i+1}^0,t_{ij}^1\}
   &t_{i+1,j}^0&t_{ij}^1\\
 \{h_i^0,t_{i+1,j}^1\}
   &\{t_{ij}^0,h_{i+1}^1\}
   &t_{i,j-1}^0&h_{i+1}^1\\
 \{t_{i,j-1}^0,t_{i+1,j}^1\}
   &\{t_{ij}^0,t_{i+1,j-1}^1\}
   &v_{j-1}^0&t_{i+1,j-1}^1
\end{array}
\]
By \eqref{eq:base-orders} and its factor exchange,
the cones $\langle M\cup\{w\}\rangle$ in the three
rows are faces of staircase cones corresponding
to the following orders, respectively:
\[
\begin{aligned}
 &h_i<t_{i+1,j}<t_{i+1,j+1}<h_{i+1},\\
 &t_{i,j-1}<t_{ij}<h_i<t_{i+1,j},\\
 &t_{i,j-1}<v_{j-1}<t_{ij}<t_{i+1,j}.
\end{aligned}
\]
The cutoffs are $t_{i+1,j}$, $h_i$, and $v_{j-1}$,
respectively.
In each case, the two rays of height $0$ consist
of one pure ray and one mixed ray.
Hence $\langle M\cup\{w\}\rangle$ is a fixed cone.

On the other hand, by \eqref{eq:base-sets} and \eqref{eq:orientation},
we have
\[
 t_{ij}\to t_{i+1,j},\qquad
 \langle t_{i,j-1},h_{i+1}\rangle\notin\Theta,
 \qquad
 t_{i+1,j-1}\to v_{j-1}.
\]
Thus $\langle w,q\rangle\notin\Sigma_\varepsilon$
in each case, contradicting \eqref{eq:missing-edge}.

\medskip

\paragraph{\emph{A pole}.} Finally, suppose that at least one of the four rays is a pole.
We show that there is exactly one.
Since $e_++e_-=0$ and $\langle M\rangle\in\Sigma_\varepsilon$,
the two poles cannot occur on the same side of the relation.
If they occur on opposite sides, then the heights of
the other two rays must differ by $2$, which is impossible.

Thus exactly one of the four rays is a pole.
If the ray on the same side as the pole is pure,
then \eqref{eq:component-pairs} implies that
one of the other two rays is also a pole.
Hence the ray on the same side as the pole is
a mixed ray $t_{ij}^\ell$.

By \eqref{eq:component-pairs}, the projections
of the other two rays to $\R^4$ are either
$0$ and $t_{ij}$ or $h_i$ and $v_j$.
The former is impossible since there is only one pole.
Therefore the relation is
\[
 h_i^\alpha+v_j^\beta=t_{ij}^\ell+e_\pm
\]
or its reverse, where
\[
 \alpha+\beta=\ell\pm1,\qquad
 \alpha,\beta,\ell\in\{0,1\}.
\]

Since $\langle h_i^\alpha,v_j^\beta\rangle$ is never a cone,
$M$ must be the pair containing the pole. Since $\langle M\rangle\in\Sigma_\varepsilon$,
we have $\ell=0$ if the pole is $e_-$
and $\ell=1$ if it is $e_+$.
The equality $\alpha+\beta=\ell\pm1$ then gives
\[
 h_i^1+v_j^1=t_{ij}^1+e_+,\qquad
 M=\{t_{ij}^1,e_+\}.
\]
The fixed cone and missing edge
\[
 \langle t_{ij}^1,e_+,h_{i-1}^1\rangle\in\Sigma_\varepsilon,
 \qquad
 \langle h_{i-1}^1,v_j^1\rangle\notin\Sigma_\varepsilon
\]
contradict \eqref{eq:missing-edge}.

\begin{proposition}\label{prop:cube}
For every $\varepsilon\in\{0,1\}^{18}$, the elementary
contractions of $X_\varepsilon$ are precisely the eighteen
square contractions of Lemma~\ref{lem:diagonals}. For each contraction
$X_\varepsilon\to W$, there is exactly one other complete
$\Q$-factorial small toric model over $W$, obtained by exchanging
the corresponding diagonal.
\end{proposition}

\begin{proof}
The classification follows from the preceding exclusions.
For a square contraction $X_\varepsilon\to W$, the fan of $W$
replaces the eight maximal cones in Lemma~\ref{lem:diagonals}
by the four cones
\[
 \omega_{xy}=\langle a^\ell,b^\ell,c^\ell,d^\ell,x,y\rangle,
\]
with $x,y$ as in that lemma.
For each $\omega_{xy}$, the square relation is the only linear
dependence among its generators up to a scalar. Using only the given rays, each
$\omega_{xy}$ therefore has exactly the two simplicial
subdivisions in Lemma~\ref{lem:diagonals}.
The four cones $\omega_{xy}$ share the three-dimensional face
$\langle a^\ell,b^\ell,c^\ell,d^\ell\rangle$, which forces
the same diagonal in all four cones.
Every other maximal cone of the fan of $W$ is simplicial.

A small toric morphism preserves the rays. Thus the only
distinct complete $\Q$-factorial small toric model over $W$ is the
opposite square subdivision, which is smooth by
Lemma~\ref{lem:diagonals}.
\end{proof}

The cube is therefore closed under
elementary small modifications, including those with singular
intermediate models. This proves assertions~(i) and~(ii) of
Theorem~\ref{thm:main}, apart from nonprojectivity.

\section{Nonprojectivity and a projective model}\label{sec:partner}

\subsection{Nonprojectivity}

For every $i\in\Z/3\Z$, the incidences in
Section~\ref{slab:moves} give
\[
 \langle h_i^0,h_{i+1}^1\rangle\in\Sigma_\varepsilon,
 \qquad
 \langle h_{i+1}^0,h_i^1\rangle\notin\Sigma_\varepsilon.
\]
Since $h_i^0+h_{i+1}^1=h_{i+1}^0+h_i^1$, a strictly convex
$\Sigma_\varepsilon$-linear support function $\varphi$ would satisfy
\[
 \varphi(h_i^0)+\varphi(h_{i+1}^1)
 <\varphi(h_{i+1}^0)+\varphi(h_i^1)
 \qquad(i\in\Z/3\Z).
\]
Here linearity holds on the first cone, whereas the opposite
pair lies in no cone of $\Sigma_\varepsilon$.
Summing over $i$ gives $0<0$. Thus $X_\varepsilon$ is not projective.
This completes the proof of Theorem~\ref{thm:main}(i).

\subsection{A projective model with the same rays}\label{sec:projective-model}

Let $\Delta$ be the fan obtained from that of
$\mathbb P^2\times\mathbb P^2$ by star-subdividing
\[
 \langle h_i,v_j\rangle\quad\text{at}\quad t_{ij}=h_i+v_j
 \qquad(i,j\in\Z/3\Z),
\]
in any fixed order. Each two-dimensional cone remains until its
own subdivision. Starting with the product of $\Delta$ and the
fan of $\mathbb P^1$, star-subdivide
\[
 \langle u^0,e_+\rangle\quad\text{at}\quad u^1=u^0+e_+
 \qquad(u\in\Delta(1)).
\]
Each subdivision is the blowup of a smooth invariant subvariety
of codimension two. The resulting fan $\Sigma^{\mathrm p}$
therefore defines a smooth projective fivefold $X^{\mathrm p}$ with
$\Sigma^{\mathrm p}(1)=\Sigma_\varepsilon(1)$.

We check that $\Sigma^{\mathrm p}$ refines the fan of $Z$.
Each cone of $\Delta$ lies in some $\sigma_{ij}$ and contains
no pair $h_k,v_l$, since every cone $\langle h_k,v_l\rangle$
has been subdivided. On $\sigma_{ij}$, the function $s_h-s_v$
is $1$ on pure $h$-rays, $-1$ on pure $v$-rays, and $0$ on
mixed rays. Thus, on each cone of $\Delta$, the function $s_h-s_v$
is either nonnegative or nonpositive. It follows that
$H=\max\{s_h,s_v\}$ is linear on each such cone.

Each cone $\tau\in\Sigma^{\mathrm p}$ projects into a cone of
$\Delta$. The subdivisions at the rays $u^1$ give
\[
\begin{array}{c|c|c}
 \text{rays of }\tau & \text{region containing }\tau & F|_\tau\\ \hline
 e_-\in\tau(1) & z\le0 & H-z\\
 e_+\in\tau(1) & z\ge H & z\\
 e_-,e_+\notin\tau(1) & 0\le z\le H & H
\end{array}
\]
Indeed, cones containing $e_-$ are unchanged, and no cone
containing $e_+$ contains a lower lift after all
$\langle u^0,e_+\rangle$ have been subdivided.
Thus $F$ is linear on every cone of $\Sigma^{\mathrm p}$, giving
a projective birational morphism
\[
 f^{\mathrm p}\colon X^{\mathrm p}\longrightarrow Z,
 \qquad K_{X^{\mathrm p}}=(f^{\mathrm p})^*K_Z.
\]
The crepant identity follows from $F(u)=1$ on every primitive
ray generator. Proposition~\ref{prop:anti} now completes the proof
of Theorem~\ref{thm:main}(iii).

Since $Z$ is projective and $X_\varepsilon$ is not,
$X_\varepsilon\to Z$ is not projective. Thus the relative toric
minimal model program for projective morphisms~\cite{FujinoSatoMori}
does not apply.

\begin{remark}[Products with projective spaces]\label{rem:products}
Let $m\geq 1$ and let $\Delta_m$ be the fan of $\mathbb P^m$.
For each $\varepsilon\in\{0,1\}^{18}$, the
primitive collections of $\Sigma_\varepsilon\times\Delta_m$
and their relations come from the two factors. Since cones in the product are pairs of cones in the
factors, \eqref{eq:extension} holds for such a relation exactly
when it holds in the corresponding factor (see also the proof of
\cite[Corollary~1.2]{FujinoSatoSevenfold}). The unique primitive collection of
$\Delta_m$ gives the projection onto $X_\varepsilon$, the only
new elementary contraction. It is of fiber type.

By Proposition~\ref{prop:cube}, every elementary small contraction
is therefore the product of a square contraction
$X_\varepsilon\to W$ with the identity on $\mathbb P^m$.
The nonsimplicial maximal cones of the target fan are
$\omega_{xy}\times\tau$, where $\omega_{xy}$ is as in the proof of
Proposition~\ref{prop:cube} and $\tau$ runs over the maximal cones
of $\Delta_m$. In a simplicial subdivision with the same rays,
each full-dimensional cone in $\omega_{xy}\times\tau$ must
contain all the rays of $\{0\}\times\tau$. Thus the only choice
is a diagonal in the first factor. The cones share the face
$\langle a^\ell,b^\ell,c^\ell,d^\ell\rangle\times\{0\}$,
forcing the same diagonal throughout. Hence the opposite small
modification also comes from the first factor.

Conversely, each of the eighteen flops induces a flop of the product.
Hence the component is again an $18$-dimensional cube.
Each product is smooth and contains the corresponding nonprojective
fivefold as a closed subvariety, so it is nonprojective.
\end{remark}

\subsection{Geodesic triangulations of the four-sphere}\label{sec:sphere}

Intersecting the cones of a complete simplicial fan in $\R^5$
with the unit sphere gives a triangulation of $S^4$ by geodesic
simplices. Conversely, taking positive spans recovers the fan.
We use geometric bistellar flips for vector configurations as in
\cite[Section~1]{SantosFew}; positive rescaling of the vectors
does not change these flips.
For a fixed finite set $\mathcal V\subset S^4$, the vertices of
the spherical flip graph are geodesic triangulations of $S^4$
with vertices in $\mathcal V$, and its edges are these geometric
flips. A triangulation is full if its vertex set is exactly
$\mathcal V$. We keep the points fixed and do not identify
triangulations under symmetries.

\begin{corollary}\label{cor:sphere}
Let
\[
 \mathcal R=
 \{u^\ell\mid u\in\Theta(1),\ \ell\in\{0,1\}\}
 \cup\{e_+,e_-\},
 \qquad
 \mathcal V=\left\{\frac{r}{\|r\|}\,\middle|\, r\in\mathcal R\right\}\subset S^4.
\]
Then $|\mathcal V|=32$. Both the spherical flip graph on
$\mathcal V$ and its induced graph on full triangulations
have at least five connected components. In each graph,
at least four components are isomorphic to the graph of
the $18$-dimensional cube.
\end{corollary}

\begin{proof}
Write $\mathcal S_\varepsilon$ for the full spherical triangulation
obtained from $\Sigma_\varepsilon$.
Lemma~\ref{lem:diagonals} gives eighteen independent geometric
flips of $\mathcal S_\varepsilon$.
We show that these are all its geometric flips.

Work with the primitive ray generators in $\mathcal R$.
Let $P\sqcup M$ be the circuit of a geometric flip, with
$P,M\ne\varnothing$. Here a circuit is a minimally linearly
dependent set, and $P$ and $M$ are the positive and negative
supports of its relation.
Choose the signs so that the maximal cones being removed are generated by
\[
 C_p\cup J,\qquad
 C_p=(P\setminus\{p\})\cup M,\qquad p\in P,
\]
where $J$ ranges over the maximal faces of a common simplicial
complex $\mathcal L$, disjoint from $P\cup M$.
They are replaced by the cones generated by
\[
 P\cup(M\setminus\{m\})\cup J\qquad(m\in M).
\]
This is the common-link condition in the definition of a
geometric flip.

Fix a maximal face $J$ of $\mathcal L$.
For each $p\in P$, the five vectors in $C_p\cup J$ form a
basis of $\Z^5$, since $\Sigma_\varepsilon$ is smooth.
Expressing $p$ in this basis gives an integral relation with
coefficient $1$ at $p$.
The six vectors in $P\cup M\cup J$ have a unique linear
relation up to a scalar, supported on the circuit.
Its primitive integral relation therefore has coefficient $1$
at every $p\in P$:
\[
 \sum_{p\in P}p=\sum_{m\in M}b_m m,
 \qquad b_m\in\Z_{>0}.
\]
Every proper subset of $P$ spans a cone of $\Sigma_\varepsilon$,
and $M$ also spans a cone.
The relation gives a nonzero point in
$\operatorname{relint}\langle P\rangle\cap
\operatorname{relint}\langle M\rangle$.
Since $P\cap M=\varnothing$, the fan axioms imply
$\langle P\rangle\notin\Sigma_\varepsilon$.
Thus $P$ is a primitive collection and the displayed relation
is its primitive relation.

We check the cone extension criterion
\eqref{eq:extension}.
After the flip, $P$ spans a cone and $M$ does not.
Hence every maximal cone of $\Sigma_\varepsilon$ containing
$M$ must be removed by the flip.
Let $L\subset\mathcal R\setminus(P\cup M)$ and suppose
$\langle M\cup L\rangle\in\Sigma_\varepsilon$.
Extend this cone to a maximal cone. It has the form
$\langle C_q\cup J'\rangle$ for some $q\in P$ and some
maximal face $J'$ of $\mathcal L$, so $L\subseteq J'$.
Therefore
\[
 \langle M\cup(P\setminus\{p\})\cup L\rangle
 \in\Sigma_\varepsilon\qquad(p\in P).
\]
Proposition~\ref{prop:criterion} shows that the primitive relation
is contractible. By Proposition~\ref{prop:cube}, it is one of
the eighteen square relations.
In particular, no flip deletes a vertex.
The common link is determined by the triangulation, so each
square gives exactly the neighbor in Lemma~\ref{lem:diagonals}.
The $2^{18}$ triangulations $\mathcal S_\varepsilon$ thus form
an entire $18$-cube component in both graphs.

For every member of this component, we have
\[
 \langle h_i^0,h_{i+1}^1\rangle\in\Sigma_\varepsilon,
 \qquad
 \langle h_{i+1}^0,h_i^1\rangle\notin\Sigma_\varepsilon
 \qquad(i\in\Z/3\Z),
\]
and the same holds with $v$ in place of $h$.
Interchanging the two coordinates in the first $\R^2$ factor
preserves $\mathcal R$ and reverses these choices for $h$ only;
the corresponding interchange in the second factor reverses
them for $v$ only.
These orthogonal lattice automorphisms preserve $\mathcal V$.
The four images of the cube component are therefore pairwise
disjoint. Every fan in them is nonprojective.
The projective fan $\Sigma^{\mathrm p}$ constructed above has
the same rays, so its full spherical triangulation belongs
to a fifth component in both graphs.
\end{proof}

\section{A disconnected flip graph in dimension four}\label{sec:flips}

With $E$ as in Theorem~\ref{thm:disconnected}, put
$U=\Theta(1)=\{h_i,v_j,t_{ij} \mid i,j\in\Z/3\Z\}
=(E\times E)\setminus\{0\}$.
Recall from Section~\ref{sec:anti} that
$B=T\times T$, where $T=\conv\{a_0,a_1,a_2\}$,
and that $H$ is the gauge of $B$.
The configuration of
Theorem~\ref{thm:disconnected} is
\[
 \mathcal A=\{0\}\cup U\cup 2U,\qquad \conv(\mathcal A)=2B.
\]
We refer to $U$ and $2U$ as the inner and outer layers, respectively.

\subsection{Taking a section}\label{sec:section}
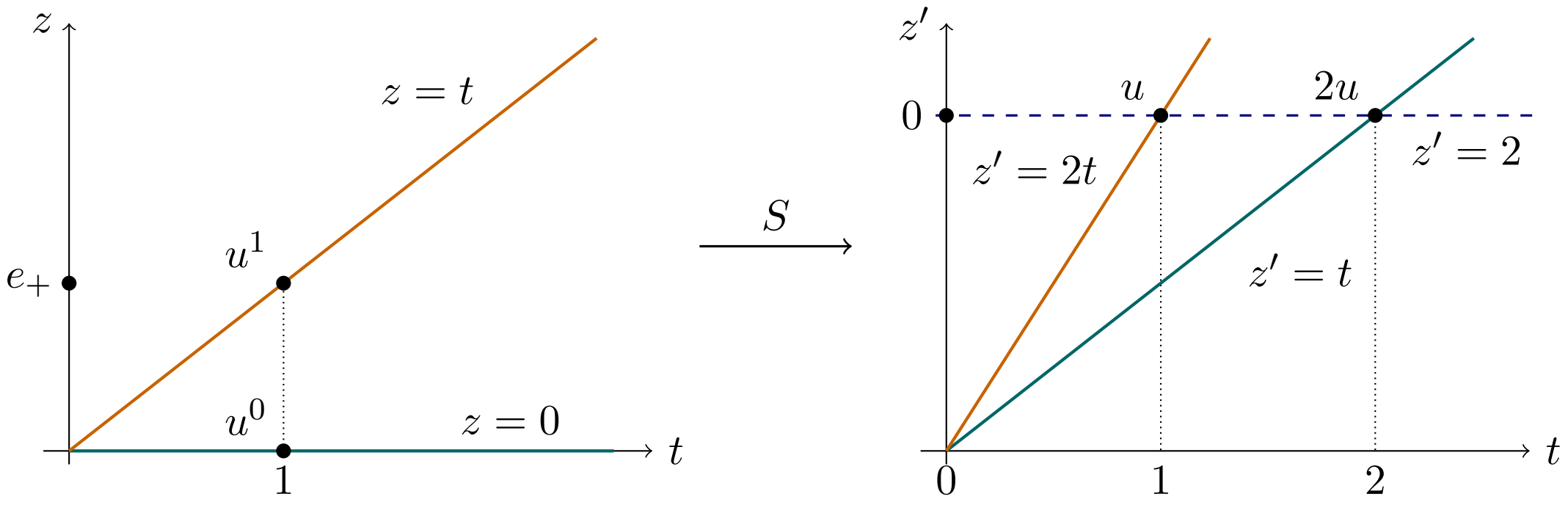
\begin{figure}[htbp]
\centering
\begin{tikzpicture}[x=55pt,y=43pt,font=\small,
  axis/.style={->,thin}, guide/.style={densely dotted,thin},
  low/.style={draw=teal!80!black,thick},
  high/.style={draw=orange!78!black,thick},
  cut/.style={draw=blue!45!black,dashed,semithick}]
  \draw[axis] (-.12,0)--(2.72,0) node[right] {$t$};
  \draw[axis] (0,-.08)--(0,2.55) node[left] {$z$};
  \draw[guide] (1,0)--(1,1);
  \draw[low] (0,0)--(2.54,0) node[pos=.81,above] {$z=0$};
  \draw[high] (0,0)--(2.46,2.46) node[pos=.80,above left] {$z=t$};
  \fill (0,1) circle (1.9pt) node[left] {$e_+$};
  \fill (1,0) circle (1.9pt) node[above left] {$u^0$} node[below] {$1$};
  \fill (1,1) circle (1.9pt) node[above left] {$u^1$};
  \draw[->,semithick] (2.94,1.22)--(3.65,1.22) node[midway,above] {$S$};
  \begin{scope}[xshift=225pt]
    \draw[axis] (-.12,0)--(2.72,0) node[right] {$t$};
    \draw[axis] (0,-.08)--(0,2.55) node[left] {$z'$};
    \node[below] at (0,0) {$0$};
    \foreach \x in {1,2}
      \draw[guide] (\x,2)--(\x,0) node[below] {$\x$};
    \draw[low] (0,0)--(2.46,2.46);
    \node[right] at (1.33,1.08) {$z'=t$};
    \draw[high] (0,0)--(1.23,2.46);
    \node[left] at (.78,1.69) {$z'=2t$};
    \draw[cut] (-.05,2)--(2.76,2) node[below left] {$z'=2$};
    \fill (0,2) circle (1.9pt) node[left=2pt] {$0$};
    \fill (1,2) circle (1.9pt) node[above left] {$u$};
    \fill (2,2) circle (1.9pt) node[above left] {$2u$};
  \end{scope}
\end{tikzpicture}
\caption{A radial slice for $x=tu$, $u\in U$, $t\ge0$, after removal
of the lower caps. Here $H(tu)=t$, so $z'=z+t$. The images
under $S$ of the rays through $u^0$, $u^1$, and $e_+$ meet the
section $z'=2$ at $(2u,2)$, $(u,2)$, and $(0,2)$, respectively.}
\label{fig:section}
\end{figure}

Delete from $\Sigma_\varepsilon$ all cones containing $e_-$.
The remaining subfan has support $z\ge0$. Indeed, this holds
for $\Sigma_0$, and each exchange in Lemma~\ref{lem:diagonals}
preserves the support on each side of $z=0$ separately.
On the upper half-space apply the map
\[
 S(x,z)=(x,z+H(x)).
\]
By Section~\ref{sec:anti}, $H$ agrees with a single integral
linear form on the projection of each cone. Thus $S$ restricts
to a unimodular linear map on each cone. It is a homeomorphism
onto $\{(x,z) \mid z\ge H(x)\}$, so the images form a fan.
Its section at $z=2$, identified with $2B$, is a full triangulation
$\mathcal T_\varepsilon$ of $\mathcal A$. Indeed, the rays with
generators $u^0,u^1,e_+$ meet this section, after applying $S$,
at $2u,u,0$, respectively (Figure~\ref{fig:section}).
Thus the two layers contribute $15$ points each, and $e_+$
contributes the origin.

We use the original ray generators as labels for
the corresponding points of $\mathcal A$ and identify
each face with its set of labels.
Convex hulls of sets of labels are taken using
the corresponding points in $\R^4$.

Since $S$ sends the hyperplane $z=0$ to the set
$\{(x,z)\mid z=H(x)\}$, the cones in $z=0$ give
precisely the boundary triangulation of $2B$.
The cones of $\Sigma_\varepsilon$ containing $e_-$
are precisely the cones
\[
 \langle\tau(1)\cup\{e_-\}\rangle,
 \qquad
 \tau\in\Sigma_\varepsilon,\quad
 \tau\subset\{z=0\}.
\]
This follows from the construction of $\Sigma_0$
and Lemma~\ref{lem:diagonals}.
Each flop at height $0$ changes the cones in $z=0$
and the corresponding cones containing $e_-$
by the same diagonal exchange.
Flops at height $1$ change neither.

For a face $\sigma$ of a triangulation $\mathcal T$,
we define its link by
\[
 \operatorname{link}_{\mathcal T}(\sigma)
 =
 \{\tau\in\mathcal T\mid
   \sigma\cap\tau=\varnothing,\
   \sigma\cup\tau\in\mathcal T\}.
\]
We recall the definition of a geometric flip
\cite[Definition~1.1]{Santos05}.
See also \cite[Definition~A.3]{FujinoSatoThreefold}.
A circuit is a minimally affinely dependent
subset of $\mathcal A$.
It has a partition $P\sqcup M$ such that
\[
 \operatorname{relint}\conv(P)
 \cap
 \operatorname{relint}\conv(M)\ne\varnothing.
\]

Suppose that the faces
\[
 C_p=(P\setminus\{p\})\cup M
 \qquad(p\in P)
\]
belong to $\mathcal T$ and have a common link $\mathcal L$.
A geometric flip replaces the simplices
\[
 C_p\cup J\qquad(p\in P)
\]
by
\[
 P\cup(M\setminus\{m\})\cup J\qquad(m\in M),
\]
where $J$ ranges over the maximal faces of $\mathcal L$.

Each of the eighteen flops in Lemma~\ref{lem:diagonals}
induces a geometric flip of $\mathcal T_\varepsilon$.
The points labelled by $a^\ell,b^\ell,c^\ell,d^\ell$ form a circuit.
After removing the lower caps, four maximal cones from that lemma
remain for a flop at height $0$ (those with $y=d^1$), and all eight
remain for a flop at height $1$. In either case, the same pairs
$\{x,y\}$ extend each triangle on the chosen diagonal to a maximal
simplex. Thus the two triangles have the same link, so the diagonal
exchange is a geometric flip. The diagonal choices distinguish
the $2^{18}$ resulting triangulations.

\subsection{Lifting a geometric flip}

Let $P\sqcup M$ be the signed circuit of a geometric flip
from $\mathcal T_\varepsilon$, with signs chosen as above.
Thus the faces
\[
 C_p=(P\setminus\{p\})\cup M
 \qquad(p\in P)
\]
have a common link $\mathcal L$ in $\mathcal T_\varepsilon$.

Since the triangulation is full, $|P|\ge2$.
Otherwise the unique point of $P$ would lie in
the relative interior of the face $M$.
We allow $|M|=1$, which would delete a point.

\begin{lemma}\label{lem:lift}
Viewed as subsets of $\Sigma_\varepsilon(1)$, $P$ and $M$
are the positive and negative supports of a primitive relation
defining an elementary contraction of $X_\varepsilon$.
\end{lemma}

\begin{proof}
Two points require care. The map $S$ is linear on each cone,
but the rays of a circuit need not lie in one cone. We must
therefore recover the signs of the relation on the original
rays. We must also verify the cone extension criterion after
restoring the lower caps.

For each label $s$ of a point of $\mathcal A$,
write $r_s=(x_s,z_s)$ for its original primitive
ray generator and put $w_s=S(r_s)$.
Write $o$ for the label of the origin, so that $r_o=e_+$.
If $q_s\in\mathcal A$ is the point with label $s$, then
\[
 w_s=\frac{z_s+H(x_s)}{2}\,(q_s,2).
\]
Since $z_s+H(x_s)>0$, the affine dependence
among the $q_s$ in the circuit gives a linear
dependence among the $w_s$ with the same
positive and negative supports $P$ and $M$.
In fact,
it has the form
\begin{equation}\label{eq:sheared}
 \sum_{p\in P}w_p=\sum_{m\in M}b_mw_m,\qquad b_m\in\Z_{>0}.
\end{equation}
Indeed, fix a maximal face $J$ of $\mathcal L$.
For each $p\in P$, the set $C_p\cup J$ is a
maximal simplex of $\mathcal T_\varepsilon$.
Hence
\[
 \{w_s\mid s\in C_p\cup J\}
\]
is a basis of $\Z^5$ by smoothness and the
unimodularity of $S$ on the corresponding cone.
Expressing $w_p$ in this basis gives an integral
relation with coefficient $1$ at $w_p$.
Since the six vectors
\[
 \{w_s\mid s\in P\cup M\cup J\}
\]
are linearly dependent and span $\R^5$,
their linear relation is unique up to multiplication
by a scalar.
Thus the primitive integral relation of the circuit
has coefficient $1$ at every $w_p$ with $p\in P$.

\smallskip
\noindent
\emph{Returning to the original fan.}
Since $S$ is only piecewise linear, we must check
whether $P$ and $M$ are still the positive and negative
supports of a relation among the $r_s$.
Set
\[
 \delta=\sum_{p\in P}H(x_p)-\sum_{m\in M}b_mH(x_m).
\]
Recall from Section~\ref{sec:anti} that $H$ is
the maximum of six linear forms.
For each $p\in P$, we have
\[
 \langle r_s\mid s\in C_p\rangle\in\Sigma_\varepsilon.
\]
Thus, by Section~\ref{sec:anti}, we can choose
one of the six linear forms $L_p$ such that
\[
 H(x_s)=L_p(x_s)\qquad(s\in C_p).
\]
Applying $L_p$ to the projection of \eqref{eq:sheared}
gives
\[
 \delta=H(x_p)-L_p(x_p).
\]
If $x_p=0$, then $\delta=0$.
If $x_p\in U$, then $H(x_p)=1$.
By the explicit description of the six linear forms
in Section~\ref{sec:anti}, we have
\[
 L_p(x_p)\in\{1,0,-2\}.
\]
Hence
\[
 \delta\in\{0,1,3\}.
\]
Moreover, if $\delta=1$, then $x_p$ is a pure ray
since each of the six linear forms takes
the value $1$ or $-2$ on every mixed ray.
We have
\begin{equation}\label{eq:unsheared}
 \sum_{p\in P}r_p=\sum_{m\in M}b_mr_m-\delta e_+.
\end{equation}
For $\delta=0$ the signs are unchanged. Suppose $\delta>0$.
Then $o\notin P$, since $x_o=0$.

If $o\in M$, then for every
$s\in(P\cup M)\setminus\{o\}$ there exists
$p\in P$ such that $s,o\in C_p$, since $|P|\ge2$.
Hence $\langle r_s,e_+\rangle\in\Sigma_\varepsilon$.
By Section~\ref{slab:moves}, we have
\[
 z_s=1,\qquad H(x_s)=1
 \qquad(s\in(P\cup M)\setminus\{o\}).
\]
Comparing the fifth components in \eqref{eq:sheared},
we obtain
\[
 2|P|=b_o+2\sum_{m\in M\setminus\{o\}}b_m.
\]
Thus
\[
 b_o=2\left(
 |P|-\sum_{m\in M\setminus\{o\}}b_m
 \right)=2\delta.
\]
Therefore the coefficient of $e_+$ on the right-hand
side of \eqref{eq:unsheared} is
$b_o-\delta=\delta>0$.

It remains to exclude $\delta>0$ with $o\notin P\cup M$.
Put $k=|P|$.
Since $o\notin P\cup M$, we have $H(x_s)=1$
and $z_s\in\{0,1\}$ for all $s\in P\cup M$.
Comparing the fifth components in \eqref{eq:sheared},
we obtain
\[
\begin{aligned}
 k
 &\le \sum_{p\in P}(z_p+1)\\
 &=\sum_{m\in M}b_m(z_m+1)\\
 &\le 2\sum_{m\in M}b_m=2(k-\delta).
\end{aligned}
\]
Since a circuit in $\R^4$ has at most six points
and $M\ne\varnothing$, we have $k\le5$.
This excludes $\delta=3$.
Suppose that $\delta=1$.
Then $L_p(x_p)=0$ and $x_p$ is a pure ray
for every $p\in P$.
Suppose that $x_p=h_i$ and $x_{p'}=h_j$
for distinct $p,p'\in P$.
Since $L_p(h_i)=0$, the linear form $L_p$
vanishes on the first factor of $\R^2\oplus\R^2$.
Hence $L_p(h_j)=0$.
However, since $p'\in C_p$, we have
\[
 L_p(h_j)=H(h_j)=1,
\]
a contradiction.
The same argument applies to the $v$-rays.
Thus $|P|\le2$.
Since $|P|\ge2$, we obtain
\[
 k=2,\qquad \sum_{m\in M}b_m=k-\delta=1.
\]
Thus $M=\{m\}$ and $b_m=1$.
Comparing the fifth components in \eqref{eq:sheared},
we obtain
\[
 \sum_{p\in P}(z_p+1)=z_m+1.
\]
Hence $z_p=0$ for every $p\in P$ and $z_m=1$.
By the above argument, we have
$P=\{h_i^0,v_j^0\}$.
Comparing the first four components gives
$x_m=h_i+v_j=t_{ij}$.
Thus
\[
 P=\{h_i^0,v_j^0\},\qquad M=\{t_{ij}^1\}.
\]
However, by \eqref{eq:orientation} and
Section~\ref{slab:moves}, we have
\[
 \langle h_i^0,t_{ij}^1\rangle\notin\Sigma_\varepsilon,
 \qquad
 \langle v_j^0,t_{ij}^1\rangle\notin\Sigma_\varepsilon.
\]
This contradicts $C_p\in\mathcal T_\varepsilon$
for every $p\in P$.

\smallskip
\noindent\emph{Restoring the lower caps.}
We have obtained a relation with positive side $P$ and strictly
positive integral coefficients on the right, supported on $M$.
All proper subsets of $P$ are faces, as they lie in some $C_p$.
Since $P\cap M=\varnothing$ and
$\conv(P)\cap\conv(M)\ne\varnothing$,
the sets $P$ and $M$ cannot both be faces of
$\mathcal T_\varepsilon$.
Since $M\in\mathcal T_\varepsilon$, we have
$P\notin\mathcal T_\varepsilon$.
By the correspondence in Section~\ref{sec:section},
we have
\[
 \langle r_s\mid s\in P\rangle\notin\Sigma_\varepsilon,
 \qquad
 \langle r_s\mid s\in M\rangle\in\Sigma_\varepsilon
\]
and
\[
 \langle r_s\mid s\in P\setminus\{p\}\rangle
 \in\Sigma_\varepsilon
 \qquad(p\in P).
\]
Thus the relation is primitive in the sense of
Section~\ref{sec:criterion}.

We verify \eqref{eq:extension}. Let $D$ be disjoint from $P\cup M$
and suppose $M\cup D$ spans a cone of $\Sigma_\varepsilon$.
First suppose $e_-\notin D$. Extend $M\cup D$ to a maximal
simplex of $\mathcal T_\varepsilon$. Every maximal simplex
containing $M$ must disappear under the flip, since $P$ is a
face afterwards. It is therefore $C_q\cup J'$ for some $q\in P$
and some maximal face $J'$ of the common link. Since $D\subseteq J'$,
each $C_p\cup D$ is a face.

If $e_-\in D$, put $D'=D\setminus\{e_-\}$. The entire face
$M\cup D'$ lies in a supporting hyperplane of $2B$.
Since
$\operatorname{relint}\conv(P)\cap
\operatorname{relint}\conv(M)\ne\varnothing$,
the supporting hyperplane contains a strictly
positive convex combination of all the points of $P$.
Hence it contains all the points of $P$.
Applying
the preceding argument to $D'$ gives boundary faces $C_p\cup D'$.
Adjoining $e_-$ gives the required cones $C_p\cup D$.
Proposition~\ref{prop:criterion} now proves the lemma.
\end{proof}

\begin{proof}[Proof of Theorem~\ref{thm:disconnected}]
\emph{One entire component.}
By Lemma~\ref{lem:lift} and Proposition~\ref{prop:cube}, the circuit
of every flip from $\mathcal T_\varepsilon$ is one of the eighteen
squares. Its common link is determined by the triangulation.
Thus the $2^{18}$ triangulations form an entire connected
component in both graphs, with two vertices adjacent precisely
when their diagonal choices differ at one square.

\smallskip
\emph{Four disjoint copies.}
Every member of this component contains the edge
$\{2h_i,h_{i+1}\}$ and omits $\{2h_{i+1},h_i\}$ for every $i$,
by Section~\ref{slab:moves}. The same holds with $v$ in place
of $h$. Interchanging the two coordinates in the first factor
preserves $\mathcal A$ and reverses the choices for $h$ only,
since it interchanges $a_0$ and $a_1$ and fixes $a_2$.
The corresponding interchange in the second factor reverses
those for $v$ only. The four images of the component under these
independent interchanges are therefore pairwise disjoint.

\smallskip
\emph{A regular triangulation outside the four cubes.}
None of these four components contains a regular
triangulation. By symmetry it suffices to treat the original
component. If heights $\omega$ induced one of its triangulations
by lower faces, the edge incidences above would imply
\[
 \omega(2h_i)+2\omega(h_{i+1})
 <\omega(2h_{i+1})+2\omega(h_i)
 \qquad(i\in\Z/3\Z).
\]
Indeed, the two segments meet at
$\frac23(h_i+h_{i+1})$, with weights $\frac13$ and $\frac23$
in the indicated order on each segment. A lower supporting
hyperplane exposing the first lifted edge gives strict inequality
for the other pair. Summing gives a contradiction.

Let $\widehat\Sigma$ be the fan obtained
by removing all cones containing $e_-$ from
$\Sigma_\varepsilon$ and applying $S$ as in
Section~\ref{sec:section}.
Its support is the strongly convex rational polyhedral cone
\[
 \sigma=\{(x,z)\in\R^5\mid z\ge H(x)\}.
\]
Since $\widehat\Sigma$ is a subdivision of $\sigma$,
we have a proper birational toric morphism
\[
 X_{\widehat\Sigma}\longrightarrow U_\sigma.
\]
By \cite[Theorem~1.3]{FujinoSatoProjectivity},
there exists a simplicial subdivision $\widehat\Sigma'$
of $\sigma$ such that
$\widehat\Sigma'(1)=\widehat\Sigma(1)$
and the induced toric morphism
\[
 X_{\widehat\Sigma'}\longrightarrow U_\sigma
\]
is projective.
The section of $\widehat\Sigma'$ at $z=2$
gives a full triangulation of $\mathcal A$.
The restriction of a relatively strictly convex
support function to this section shows that
the triangulation is regular.
This gives a fifth component in both graphs.
\end{proof}

\begin{remark}[Independent computational verification]\label{rem:verification}
Using exact arithmetic, we independently verified the list of
elementary contractions of $X_\varepsilon$ for all $2^{18}$
choices of diagonals. For each choice, we also determined all
geometric flips of the corresponding triangulations
$\mathcal S_\varepsilon$ and $\mathcal T_\varepsilon$ directly
by enumerating circuits and comparing links.
The computations also verify the lower bound of five connected
components for each graph in Theorem~\ref{thm:disconnected}.
The code is available in \cite{FujinoSatoFivefoldCode}.
These computations are not used in the proofs.
\end{remark}

\begin{remark}\label{rem:number-of-components}
The exact numbers of connected components of the two flip
graphs in Theorem~\ref{thm:disconnected} remain unknown.
\end{remark}

\bibliographystyle{amsalpha}
\begingroup
\renewcommand{\MR}[1]{\unskip}
\bibliography{ref}
\endgroup
\end{document}